\documentclass[11pt,reqno]{amsart}
\usepackage{amsmath,amssymb}
\usepackage[letterpaper,hmargin=0.98in,vmargin=0.84in]{geometry}
\usepackage[hidelinks]{hyperref}
\hypersetup{pdftitle={Metric Diophantine Approximation on Power Curves},pdfauthor={Zirui Jiang}}
\AddToHook{cmd/@settitle/before}{\global\topskip=22pt\relax}
\numberwithin{equation}{section}
\newtheorem{theorem}{Theorem}[section]
\newtheorem{proposition}[theorem]{Proposition}
\newtheorem{lemma}[theorem]{Lemma}
\newtheorem{corollary}[theorem]{Corollary}
\theoremstyle{remark}
\newtheorem*{remark}{Remark}
\newcommand{\PP}{\mathbb P}
\title{Metric Diophantine Approximation on Power Curves}
\author{Zirui Jiang}
\address{Department of Mathematics and Statistics, University of Nevada, Reno, NV, USA}
\email{ziruij@unr.edu}
\date{}
\begin{document}
\begin{abstract}
Fix $\tau>1$. We prove that for almost every $x>0$ and every $\varepsilon>0$, there
are infinitely many triples $(p,q,r)$ with $p,q$ prime and $r$ a
positive integer satisfying
\[
 0<px-q<p^{-1/2+\varepsilon},\qquad
 0<px^\tau-r<p^{-1/2+\varepsilon}.
\]
Assume the Density Hypothesis for $\zeta(s)$ and let $\psi$ be an
eventually nonincreasing approximation function satisfying a weak
Duffin--Schaeffer condition, we also prove that for almost every $x>0$, infinitely many
triples of primes $(p,q,r)$ satisfy
\[
 0<px-q<\psi(p),\qquad 0<px^\tau-r<\psi(p).
\]
In particular, the first pair of inequalities also holds with all
three variables prime.
\end{abstract}
\maketitle
\vspace{-0.75\baselineskip}
\enlargethispage{0.5\baselineskip}
\section{Introduction}\label{sec:intro}
Let $\mathbb N=\{0,1,2,\ldots\}$, let $\PP$ be the set of positive primes,
and fix $\tau>1$. We study
simultaneous one-sided approximation to $(x,x^\tau)$ by points
$(q/p,r/p)$. Harman and Jones \cite{HJ} proved that for almost every
$x>0$ and every $\varepsilon>0$, infinitely many triples of primes
$(p,q,r)$ satisfy
\[
 0<px-q<p^{-3/16+\varepsilon},\qquad
 0<px^\tau-r<p^{-3/16+\varepsilon}.
\]
Based on this result, we obtain the following improvements.

\begin{theorem}\label{thm:powers}
Fix $\tau>1$. There is a Lebesgue-null set $E_\tau\subset(0,\infty)$
such that, for every $x\in(0,\infty)\setminus E_\tau$ and every
$\varepsilon>0$, there are infinitely many triples
$(p,q,r)\in\PP^2\times\mathbb Z_{>0}$
satisfying
\begin{equation}\label{eq:original}
 0<px-q<p^{-1/2+\varepsilon},\qquad
 0<px^\tau-r<p^{-1/2+\varepsilon}.
\end{equation}
\end{theorem}

Write $N(\sigma,T)$ for the number, counted with multiplicity, of zeros
$\beta+i\gamma$ in the open critical strip of the Riemann zeta function with $\beta\ge\sigma$ and
$0<\gamma\le T$. The classical Density Hypothesis asserts that, for every
$\xi>0$, uniformly in $1/2\le\sigma\le1$ and $T\ge 2$,
\begin{equation*}\tag{DH}\label{eq:dh}
 N(\sigma,T)\ll_\xi T^{2(1-\sigma)+\xi}.
\end{equation*}

\begin{theorem}\label{thm:wds}
Assume \eqref{eq:dh} and fix $\tau>1$. Let
$\psi:\mathbb N\to(0,\infty)$ be eventually nonincreasing. Suppose that
for some $0<\eta<1$,
\begin{equation*}\tag{WDS}\label{eq:wds}
 \sum_{p\in\PP}\frac{\psi(p)^2}{p^\eta}=\infty .
\end{equation*}
Then for Lebesgue-almost every $x>0$ there are infinitely many
$(p,q,r)\in\PP^3$ satisfying
\begin{equation}\label{eq:three}
 0<px-q<\psi(p),\qquad 0<px^\tau-r<\psi(p).
\end{equation}
\end{theorem}

Since the Riemann Hypothesis implies \eqref{eq:dh}, confirmation of
Alp\"oge's recently announced proof~\cite{Alpoge} would establish the
density assumption in Theorem~\ref{thm:wds}.

\begin{corollary}\label{cor:three}
Assume \eqref{eq:dh} and fix $\tau>1$. There is a Lebesgue-null set
$E'_\tau\subset(0,\infty)$ such that, for every
$x\in(0,\infty)\setminus E'_\tau$ and every $\varepsilon>0$,
infinitely many triples $(p,q,r)\in\PP^3$ satisfy \eqref{eq:original}.
\end{corollary}

The exponent $1/2$ is sharp as a supremum by the extremality of
nondegenerate curves \cite[Theorem~A]{KM}, since
$(x^\tau)''=\tau(\tau-1)x^{\tau-2}>0$ on $(0,\infty)$.

\section{A local lower bound for prime pairs}
\label{sec:powers}

For primes $p,q$, put $x_0=q/p$. Then $px_0=q$ and
$px_0^\tau=p^{1-\tau}q^\tau$. Lemma~\ref{lem:power-bilinear} controls
the nonzero Fourier modes in the count of prime pairs with
$\{p^{1-\tau}q^\tau\}$ in a short interval at the origin.
Proposition~\ref{prop:power-lower} associates an interval of admissible
$x$ to each such pair and sums their lengths to bound the local first
moment from below.

For related estimates for monomial sums over unrestricted integer
variables, see \cite{FI,RS}.
Write $e(t)=\exp(2\pi i t)$ and $\{t\}=t-\lfloor t\rfloor$.

\begin{lemma}\label{lem:power-bilinear}
Let $a,b\ne0$ be real with $a+b=1$ and fix compact intervals
$U,V\subset(0,\infty)$. Let $P\ge1$ be real and $L\ge1$ integral.
For $L\le h<2L$ integral, $u\in PU$ and $v\in PV$ prime, and complex
coefficients of modulus at most one, we have
\begin{equation}\label{eq:power-bilinear}
 \left|\sum_{h,u,v}\gamma_h\alpha_u\beta_v e(h u^a v^b)\right|
 \ll_{a,b,U,V} LP^{3/2}+L^{3/2}P .
\end{equation}
The $u$- and $v$-sums may independently range over subsets of these primes.
\end{lemma}

\begin{proof}
Denote the sum by $T$. With
\[
 X_{h,u}=h(u/P)^a,\qquad Y_v=P(v/P)^b,
 \qquad X_{h,u}Y_v=hu^av^b,
\]
choose $C\ge1$ so that $|X_{h,u}|\le CL$ and $|Y_v|\le CP$.
The double large sieve \cite[Lemma~8]{RS}, applied to
$X_{h,u}/(CL)$ and $Y_v/(CP)$ with parameter $C^2LP$, gives
\[
 \begin{aligned}
 |T|^2&\ll LP N_XN_Y,\\
 N_X&=\#\{(h,u,h',u'):\ |X_{h,u}-X_{h',u'}|\le P^{-1}\},\\
 N_Y&=\#\{(v,v'):\ |Y_v-Y_{v'}|\le L^{-1}\}.
 \end{aligned}
\]
Since $|Y_v-Y_{v'}|\gg_{b,V}|v-v'|$, we have $N_Y\ll P$.
For fixed $h,h'$, the mean value theorem gives
\[
 |X_{h,u}-X_{h',u'}|\le P^{-1}
 \quad\Longrightarrow\quad
 \left|\frac{u'}{u}-(h/h')^{1/a}\right|\ll (LP)^{-1}.
\]
For $u'\ne u$ the reduced fractions $u'/u$ are distinct and
$\gg_U P^{-2}$ apart, giving $O(1+P/L)$ pairs per $(h,h')$.
For $u'=u$ the constraint becomes $|h-h'|(u/P)^a\le P^{-1}$,
hence $h=h'$ for $P>(\min_{t\in U}t^a)^{-1}$. Thus
\[
 N_X\ll L^2(1+P/L)+LP\ll L^2+LP,\qquad
 |T|\ll \bigl(LP^2(L^2+LP)\bigr)^{1/2}
       \ll LP^{3/2}+L^{3/2}P.
\]
For the remaining bounded range of $P$, the trivial bound $|T|\ll_{a,U,V}L$ suffices.
\end{proof}

Fix $\gamma>0$ and choose $K\in C_c^\infty((0,\min(1,\gamma)))$ with
$0\le K\le1$ and $m=\int K>0$. For $0<\delta\le1$, put
$K_\delta(z)=K(\{z\}/\delta)$. Its Fourier coefficients satisfy
\[
 \widehat K_\delta(0)=m\delta,\qquad
 |\widehat K_\delta(h)|=\delta|\widehat K(\delta h)|
       \ll_K\delta(1+\delta |h|)^{-4}.
\]
For fixed half-open subintervals $U_0\subset U$, $V_0\subset V$ and
$P^{-1}\le\delta\le1$, absolute Fourier expansion gives
\begin{equation}\label{eq:power-window-box}
 \sum_{\substack{u\in PU_0,\ v\in PV_0\\u,v\text{ prime}}}
 K_\delta(u^a v^b)
 =m\delta\,\pi(PU_0)\pi(PV_0)+O_{a,b,U,V,K}(P^{3/2}),
\end{equation}
where $\pi(E)=\#(E\cap\PP)$. Let $E_L$ be the contribution of
$L\le |h|<2L$ to the Fourier expansion, with $L=2^j$ and $w=\delta L$.
Applying Lemma~\ref{lem:power-bilinear} to each sign of $h$ gives
\[
 |E_L|\ll \frac{\delta(LP^{3/2}+L^{3/2}P)}{(1+w)^4}
 \ll P^{3/2}\big((1+w)^{-1}-(1+2w)^{-1}\big),
\]
since $L/P\le w$. Summing over $j\ge0$ gives \eqref{eq:power-window-box}.

\begin{proposition}\label{prop:power-lower}
Fix $\tau>1$, $0<\theta<1/2$ and $I=[A,B]$ with $0<A<B$.
Let $P=2^{n+2}$, $n\ge0$, $\delta=P^{-\theta}$ and
$G_P=P\delta^2/(\log P)^2$. Write $F_P(x)$ for the number of triples
$(p,q,r)$ with $p,q$ prime, $r$ a positive integer and
\[
 P<p\le2P,\qquad 0<px-q<p^{-\theta},\qquad 0<px^\tau-r<p^{-\theta}.
\]
There exists $c=c(I,\tau,\theta)>0$ such that, for every nonempty open
interval $J$ with $\overline J\subset(A,B)$,
\begin{equation}\label{eq:power-first-moment}
 \int_J F_P(x)\,dx\ge c|J|G_P
\end{equation}
for all sufficiently large $n$ depending on $J$.
\end{proposition}

\begin{proof}
Write $J=(y-s,y+s)$, $J_0=(y-s/4,y+s/4)$ and $E=(5/4,7/4)\times J_0$.
The map $\Phi(t,x)=(t,tx)$ is injective on $E$, with $\det D\Phi=t$.
By Vitali's covering theorem, $\Phi(E)$ contains a finite family of
disjoint closed axis-parallel squares $Q$ satisfying
\[
 \sum_Q|Q|\ge\tfrac12|\Phi(E)|=\tfrac12\int_E t\,dt\,dx
 =\tfrac{3}{32}|J|.
\]
Set $M=\tau B^{\tau-1}$ and take $K$ as above with $\gamma=1/(4(1+MB))$.
Let $U_Q,V_Q$ be the coordinate intervals of $Q$, open on the left. Define
\[
 z=p^{1-\tau}q^\tau,\qquad
 \mathcal A_Q=\{(p,q)\in(PU_Q\times PV_Q)\cap\PP^2:\{z\}\le\gamma\delta\}.
\]
By $K_\delta(z)\le\mathbf 1_{[0,\gamma\delta]}(\{z\})$,
\eqref{eq:power-window-box} with $(a,b)=(1-\tau,\tau)$,
and the prime number theorem \cite[Corollary~8.30]{IK},
\[
 \begin{aligned}
 \#\mathcal A_Q
 &\ge m\delta\,\pi(PU_Q)\pi(PV_Q)-C_Q P^{3/2}\\
 &\ge \tfrac m2|Q|\,\delta P^2/(\log P)^2\qquad(n\ge n_0(Q)),
 \end{aligned}
\]
since $\pi((cP,dP])\sim(d-c)P/\log P$ for fixed $0<c<d$ and
$P^{\theta-1/2}(\log P)^2=o(1)$. Here $m=\int K$ is independent of $J$.

For $(p,q)\in\mathcal A_Q$, put $x_0=q/p$ and $r=\lfloor z\rfloor$. Then
\[
 (p/P,q/P)\in\Phi(E)\quad\Longrightarrow\quad
 \tfrac54P<p<\tfrac74P,\quad x_0\in J_0,\quad
 px_0^\tau-r=\{z\}\le\gamma\delta .
\]
For large $n$, $r\ge1$ and $\ell=\delta/(8P(1+M))<3s/4$.
Thus $(x_0,x_0+\ell)\subset J$ and, for $0<h<\ell$,
\[
 \begin{aligned}
 0<p(x_0+h)-q &=ph\le 2P\ell,\\
 0<p(x_0+h)^\tau-r
   &=\{z\}+p\big((x_0+h)^\tau-x_0^\tau\big)
     \le\gamma\delta+2PM\ell.
 \end{aligned}
\]
Both bounds are $\le\delta/2<2^{-\theta}\delta\le p^{-\theta}$.
Summing the interval lengths over distinct prime pairs gives
\[
 \int_J F_P(x)\,dx\ge\ell\sum_Q\#\mathcal A_Q
 \gg_{I,\tau,\theta}\frac{\delta}{P}
        \frac{\delta P^2}{(\log P)^2}\sum_Q |Q|
 \gg_{I,\tau,\theta}|J|G_P.\qedhere
\]
\end{proof}
\section{An upper bound for the local counting function}\label{sec:metric}

Lemma~\ref{lem:dual-stationary} bounds the number of Fourier modes for
which the value of the phase at its stationary point is close to an integer.
Proposition~\ref{prop:metric-majorant} combines this estimate with Selberg
weights on $p$ and $q$ to obtain the pointwise bound $F_P\le CG_P+R_P$
with $\|R_P\|_{L^1(I)}=o(G_P)$.

Fix $f(x)=x^\tau$, $\tau>1$, and $I=[\alpha,\beta]$ with
$0<\alpha<\beta$. Put $I^*=[\alpha/2,2\beta]$ and $V=f'(I^*)$.
On $I^*$ we have $0<m\le f''\le M$ for some $m,M$. For $\xi>0$, write
\[
 c_\xi=(\xi/\tau)^{1/(\tau-1)},\qquad
 F(\xi)=f(c_\xi)-\xi c_\xi .
\]
Then $F'(\xi)=-c_\xi$ and $F''(\xi)=-1/f''(c_\xi)$. In particular,
$|F''|$ is bounded above and away from zero on $V$, and $F''$ is
Lipschitz there since $F$ is smooth on $(0,\infty)$. Write $\|y\|$
for the distance from $y$ to the nearest integer.

\begin{lemma}\label{lem:dual-stationary}
Let $D,K\ge1$ be integers and $1\le d_1,d_2,d_3\le D$ be integers.
For $h,k\in\mathbb Z$, $k\ne0$, set
\begin{equation}\label{eq:metricphase}
 a=d_1h/d_2,\qquad b=d_1k/d_3,\qquad \xi=-a/b .
\end{equation}
When $\xi\in V$ put $v=bF(\xi)$. For $0<u\le1/2$ and $0<\nu\le1$,
\begin{equation}\label{eq:dual-stationary}
 \#\{(h,k):K\le|k|<2K,\ \xi\in V,\ \|v\|\le u\}
 \ll_{I,\tau,\nu}D^6(uK^2+K^{1+\nu}).
\end{equation}
\end{lemma}
\begin{proof}
For each sign $\sigma=\operatorname{sgn}(k)$, the injection
$(h,k)\mapsto(A,B)=(-\sigma d_1d_3h,d_1d_2|k|)$ satisfies
\[
 A/B=\xi,\qquad BF(A/B)=\sigma d_2d_3v,\qquad 1\le B\le Q:=2D^2K.
\]
Put
\[
 N(Q,z)=\#\{(A,B)\in\mathbb Z^2:1\le B\le Q,\ A/B\in V,\ \|BF(A/B)\|\le z\}.
\]
For $Q\ge4$ and $0\le z<1/8$, take $t=\max(2z,Q^{-1})$.
Since $z<t\le1/2$, Huang's estimate \cite[Theorem~3]{Huang} gives
\begin{align*}
 N(Q,z)&\ll tQ^2+\sqrt{t}\,Q^{3/2}\log(2/t)+Q^{1+\nu}\\
       &\ll tQ^2+Q\log^2(2Q)+Q^{1+\nu}
        \ll zQ^2+Q^{1+\nu},
\end{align*}
using $2ab\le a^2+b^2$ and $tQ^2\le2zQ^2+Q$.
For $z\ge1/8$ or $Q<4$, use $N(Q,z)\ll_V Q^2$.
Both signs together contribute at most $2N(Q,d_2d_3u)$, since
$\|BF(A/B)\|\le d_2d_3\|v\|$. Thus, with $z=d_2d_3u$,
\[
 2N(Q,z)\ll_{I,\tau,\nu}D^6uK^2+D^{2+2\nu}K^{1+\nu}
 \ll D^6(uK^2+K^{1+\nu}). \qedhere
\]
\end{proof}

\begin{proposition}\label{prop:metric-majorant}
Fix $0<\theta<1/2$. For $P=2^{n+2}$, $n=0,1,\ldots$, put
$\delta=P^{-\theta}$ and let $F_P(x)$ count the triples
$(p,q,r)\in\PP^2\times\mathbb Z_{>0}$ satisfying
\[
 P<p\le2P,\qquad 0<px-q<p^{-\theta},\qquad 0<pf(x)-r<p^{-\theta}.
\]
There are $C>0$ and nonnegative integrable functions $R_P$ on $I$
such that for every such $P$ and every $x\in I$,
\begin{equation}\label{eq:metric-majorant}
 F_P(x)\le CG_P+R_P(x),\qquad G_P=\frac{P\delta^2}{(\log P)^2},
 \qquad \lim_{n\to\infty}\frac{1}{G_P}\int_I R_P(x)\,dx=0 .
\end{equation}
\end{proposition}
\begin{proof}
Take $W\in C_c^\infty(\mathbb R)$ with $W\ge\mathbf 1_{[0,1]}$, and set
$w_0=\int W$. For $1\le d_i\le D$, $d_i\in\mathbb Z$, write
$\mathcal J=(P/d_1,2P/d_1]\cap\mathbb Z$ and
\[
 N_{\boldsymbol d}(x)=
 \sum_{s\in\mathcal J}\sum_{q',r'\in\mathbb Z}
 W\!\left(\frac{d_1sx-d_2q'}{\delta}\right)
 W\!\left(\frac{d_1sf(x)-d_3r'}{\delta}\right).
\]
We first establish the uniform estimate
\begin{equation}\label{eq:metric-divisors}
 \|N_{\boldsymbol d}-M_{\boldsymbol d}\|_{L^1(I)}
 \ll_{I,\tau,W} D^8\log(2P)(1+\sqrt P\,\delta^{11/8}),
 \qquad M_{\boldsymbol d}=\frac{w_0^2P\delta^2}{d_1d_2d_3}.
\end{equation}
For $g(x)=ax+bf(x)$, $a=d_1h/d_2$, $b=d_1k/d_3$, Poisson summation gives
\[
 N_{\boldsymbol d}(x)=\sum_{h,k\in\mathbb Z}c_{d_2}(h)c_{d_3}(k)
                  \sum_{s\in\mathcal J}e(sg(x)),\qquad
 c_d(h)=\frac{\delta}{d}\,\widehat W(h\delta/d),
\]
where $\widehat W(t)=\int W(y)e(-ty)\,dy$. Rapid decay gives
\begin{equation}\label{eq:metric-coefficients}
 |c_d(h)|\ll_W (\delta/d)(1+|h|\delta/d)^{-4},\qquad
 \sum_{h\in\mathbb Z}|c_d(h)|\ll_W1 .
\end{equation}
The zero mode is $Jc_{d_2}(0)c_{d_3}(0)=M_{\boldsymbol d}+O_W(1)$,
where $J=\#\mathcal J=P/d_1+O(1)$. For $(h,k)\ne(0,0)$ we use $J\le P$ and
\[
 \left|\sum_{s\in\mathcal J}e(sy)\right|\le K_P(y),\qquad
 K_P(y)=\frac1{\max(P^{-1},\|y\|)} .
\]

On any subinterval $L\subset I$ where $g'$ is monotone and
$|g'|\ge t>0$,
\begin{equation}\label{eq:metric-branch}
 \int_L K_P(g(x))\,dx\ll (|L|+t^{-1})\log(2P).
\end{equation}
Put $\mu_P=\int_0^1 K_P=2(1+\log(P/2))$ and
$H_P(y)=\int_0^y(K_P-\mu_P)$. By periodicity, $\|H_P\|_\infty\le\mu_P$.
For $L=[l,r]$, integration by parts gives
\[
 \int_L (K_P(g(x))-\mu_P)\,dx
 =\left[\frac{H_P(g(x))}{g'(x)}\right]_l^r
   -\int_L H_P(g(x))\left(\frac1{g'(x)}\right)'\,dx
 \ll \frac{\mu_P}{t},
\]
since $1/g'$ is monotone with fixed sign on $L$.

Since $f'(I)\subset V^\circ$, the nonstationary modes satisfy
\[
 |g'(x)|=
 \begin{cases}
 |a|\ge D^{-1}, & k=0,\ h\ne0,\\
 |b|\,|f'(x)-\xi|\gg_{I,\tau}|b|\ge D^{-1}, & k\ne0,\ \xi\notin V .
 \end{cases}
\]
Their total contribution is $O_{I,\tau,W}(D\log(2P))$ by
\eqref{eq:metric-coefficients} and \eqref{eq:metric-branch}.

For $k\ne0$, $\xi\in V$, write $c=c_\xi$,
$\rho=\max(P^{-1},\|v\|)$ and $s_0=(\rho/(2M|b|))^{1/2}$.
Since $g(c)=v$, $g'(c)=0$ and $g''=bf''$, Taylor's formula gives, for $x\in I$,
\begin{align*}
 |x-c|\le s_0 &\implies |g(x)-v|\le M|b|s_0^2=\rho/2,\\
 |x-c|\ge s_0 &\implies |g'(x)|\ge m|b|s_0 .
\end{align*}
On $|x-c|\le s_0$ we have
$\max(P^{-1},\|g(x)\|)\ge\max(P^{-1},\|v\|-\rho/2)\ge\rho/2$.
Thus \eqref{eq:metric-branch} on the two outer intervals yields
\begin{equation}\label{eq:metric-mode}
 \begin{aligned}
 \int_I K_P(g(x))\,dx
   &\ll s_0/\rho+\bigl(|I|+(m|b|s_0)^{-1}\bigr)\log(2P)\\
   &\ll_{I,\tau}\log(2P)\bigl(1+|b|^{-1/2}\rho^{-1/2}\bigr).
 \end{aligned}
\end{equation}

Set $\nu=1/8$ and
$\mathcal B_K=\{(h,k):K\le|k|<2K,\ \xi\in V\}$ for dyadic $K\ge1$.
Dyadic summation up to $\rho^{-1/2}\le\sqrt P$ and
Lemma~\ref{lem:dual-stationary} give
\begin{align*}
 \sum_{\mathcal B_K}\rho^{-1/2}
 &\ll \#\mathcal B_K+
   \sum_{\substack{2\le T\le\sqrt P\\ T\ {\rm dyadic}}}
    T\,\#\{(h,k)\in\mathcal B_K:\|v\|\le T^{-2}\}\\
 &\ll_{I,\tau} D^6(K^2+\sqrt P\,K^{1+\nu}).
\end{align*}
By \eqref{eq:metric-coefficients}, the constant term of
\eqref{eq:metric-mode} contributes $O_{I,\tau,W}(\log(2P))$. On $\mathcal B_K$,
\[
 |b|\ge K/D,\qquad
 |c_{d_2}(h)c_{d_3}(k)|\ll_W\delta^2(1+K\delta/D)^{-4}.
\]
Consequently,
\begin{align*}
 \sum_K\sum_{(h,k)\in\mathcal B_K}
 \frac{|c_{d_2}(h)c_{d_3}(k)|}{\sqrt{|b|\rho}}
 &\ll D^{13/2}\delta^2
 \sum_K\frac{K^{3/2}+\sqrt P\,K^{5/8}}{(1+K\delta/D)^4}\\
 &\ll D^{13/2}\delta^2
 \bigl((D/\delta)^{3/2}+\sqrt P\,(D/\delta)^{5/8}\bigr)\\
 &\ll D^8(1+\sqrt P\,\delta^{11/8}).
\end{align*}
Here the dyadic $K$-sum is split at $D/\delta$ and the constants depend
only on $I,\tau,W$. The Poisson series converges absolutely and uniformly on
$I$ by \eqref{eq:metric-coefficients} and $|\sum_{s\in\mathcal J}e(sg)|\le J$.
Summing the mode estimates gives \eqref{eq:metric-divisors}.

Take $Y=\lfloor P^\kappa\rfloor$ with
$0<24\kappa<\min(1-2\theta,1/2-5\theta/8)$. The Selberg coefficients
supported on $1\le d\le Y$ satisfy
\begin{equation}\label{eq:metric-selberg}
 \lambda_1=1,\quad \sum_{d\le Y}|\lambda_d|\le Y^2,\quad
 \sum_{d,e\le Y}\frac{\lambda_d\lambda_e}{[d,e]}=L_Y^{-1},
 \qquad L_Y=\sum_{j\le Y}\frac{\mu(j)^2}{\varphi(j)} .
\end{equation}
Indeed, for $j,d\le Y$ put
\[
 y_j=\frac{\mu(j)}{\varphi(j)L_Y},\qquad
 \lambda_d=d\sum_{\substack{j\le Y\\d\mid j}}\mu(j/d)y_j .
\]
Thus $\lambda_1=\sum_j|y_j|=1$, $|\lambda_d|\le d$, and
$\sum_{d\le Y}|\lambda_d|\le Y^2$. By M\"obius inversion and
$\sum_{j\mid n}\varphi(j)=n$,
\[
 \sum_{d,e\le Y}\frac{\lambda_d\lambda_e}{[d,e]}
 =\sum_{j\le Y}\varphi(j)
    \left(\sum_{\substack{d\le Y\\j\mid d}}\frac{\lambda_d}{d}\right)^2
 =\sum_{j\le Y}\varphi(j)y_j^2=L_Y^{-1}.
\]
Writing $n=a^2j$ with $j$ squarefree gives
\[
 \kappa\log P\le \log(Y+1)\le\sum_{n\le Y}\frac1n
 \le\zeta(2)\sum_{j\le Y}\frac{\mu(j)^2}{j}\le\zeta(2)L_Y .
\]

Put $\Lambda_Y(m)=(\sum_{d\mid m,\,d\le Y}\lambda_d)^2$.
For each counted triple and all sufficiently large $P$,
\[
 \min(p,q)>\min(P,P\alpha-1)>Y,\qquad \Lambda_Y(p)\Lambda_Y(q)=1 .
\]
Since $p^{-\theta}\le\delta$ and $W\ge\mathbf 1_{[0,1]}$, the product of
the two bumps majorizes the window indicators. Uniformly on its support,
$q=px+O_W(\delta)$ and $r=pf(x)+O_W(\delta)$, hence for large $P$,
\[
 0\le q\le\lceil2P(\beta+1)\rceil,\qquad
 0\le r\le\lceil2P(\beta+1)^\tau\rceil.
\]
Expanding the two weights on this finite box, write
$\boldsymbol e=(d,e,d',e')\in\{1,\ldots,Y\}^4$ and
\[
 w_{\boldsymbol e}=\lambda_d\lambda_e\lambda_{d'}\lambda_{e'},\qquad
 \boldsymbol d(\boldsymbol e)=([d,e],[d',e'],1).
\]
Then $\max_i d_i(\boldsymbol e)\le Y^2$ and, by \eqref{eq:metric-selberg},
\begin{align*}
 F_P(x)&\le\sum_{\boldsymbol e}w_{\boldsymbol e}N_{\boldsymbol d(\boldsymbol e)}(x)
 \le \frac{w_0^2P\delta^2}{L_Y^2}+R_P(x),\\
 R_P(x)&=\sum_{\boldsymbol e}|w_{\boldsymbol e}|\,
     |N_{\boldsymbol d(\boldsymbol e)}(x)-M_{\boldsymbol d(\boldsymbol e)}|,
 \qquad \sum_{\boldsymbol e}|w_{\boldsymbol e}|\le Y^8 .
\end{align*}
For the finitely many initial blocks take $R_P=F_P$.
Now $w_0^2P\delta^2/L_Y^2\ll_{W,\kappa}G_P$, and
\eqref{eq:metric-divisors} with $D=Y^2$ gives
\begin{align*}
 \frac{\|R_P\|_{L^1(I)}}{G_P}
 &\ll_{I,\tau,W} \frac{Y^{24}\log(2P)(1+\sqrt P\,\delta^{11/8})}{G_P}\\
 &\ll_{I,\tau,W}(\log(2P))^3
   \left(P^{24\kappa-1+2\theta}+P^{24\kappa-1/2+5\theta/8}\right)=o(1).\qedhere
\end{align*}
\end{proof}
\section{Proof of Theorem~\ref{thm:powers}}\label{sec:full}

Fix $\tau>1$, $I=[a,b]\subset(0,\infty)$ with $a<b$, and $0<\theta<1/2$. Write
\[
 P_n=2^{n+2},\qquad F_n=F_{P_n},\qquad G_n=G_{P_n},
 \qquad B_n=\{x\in I:F_n(x)>0\}.
\]
On $I$, every counted triple satisfies $P_n<p\le2P_n$, $0<q<2P_n b$
and $0<r<2P_n b^\tau$. Hence $F_n$ is a finite sum of measurable indicators.
For any nonempty open interval $J$ with $\overline J\subset(a,b)$,
Propositions~\ref{prop:power-lower} and~\ref{prop:metric-majorant} give
\[
 \begin{aligned}
 c|J|G_n
 &\le \int_{J\cap B_n}F_n(x)\,dx
 \le C G_n |J\cap B_n|+\|R_{P_n}\|_{L^1(I)}\\
 &\le C G_n |J\cap B_n|+\tfrac12 c|J|G_n
 \qquad(n\ge n_0(J)),
 \end{aligned}
\]
since $\|R_{P_n}\|_{L^1(I)}=o(G_n)$. Here $c,C>0$ are independent of $J$.
For every $N\ge0$, the set $T_N=\bigcup_{n\ge N}B_n$ therefore satisfies
\[
 \frac{|J\cap T_N|}{|J|}\ge\frac{c}{2C}.
\]
By the Lebesgue density theorem, $|(a,b)\setminus T_N|=0$. Thus
\[
 \left|(a,b)\setminus\limsup_{n\to\infty}B_n\right|
 \le \sum_{N\ge0}|(a,b)\setminus T_N|=0 .
\]
Each $x\in\limsup_n B_n$ admits denominators $p>P_n$ for
infinitely many $n$.

Take the union $E_\tau$ of these null sets over
\[
 (a,b)=\bigl(1/(j+1),k+2\bigr),\qquad
 \theta_\ell=\tfrac12-(\ell+3)^{-1},\qquad j,k,\ell\in\mathbb Z_{\ge0}.
\]
Given $x\in(0,\infty)\setminus E_\tau$ and $\varepsilon>0$, choose
$j,k,\ell$ with $a<x<b$ and $(\ell+3)^{-1}<\varepsilon$.
Then infinitely many triples satisfy \eqref{eq:original}, since
$p^{-\theta_\ell}=p^{-1/2+1/(\ell+3)}\le p^{-1/2+\varepsilon}$.\qed
\section{A cubic moment for prime Mellin sums}\label{sec:mellin}

Let $w\in C_c^\infty((0,\infty);\mathbb C)$. For real $P\ge2$, put
\[
 \widetilde w(s)=\int_0^\infty w(u)u^{s-1}\,du,\qquad
 S_w(t;P)=\sum_{p\in\mathbb P}(\log p)w(p/P)(p/P)^{it},
\]
\[
 V_w(t;P)=P\widetilde w(1+it),\qquad E_w(t;P)=S_w(t;P)-V_w(t;P).
\]
Write $N_*(\sigma,U)$ for the number of nontrivial zeros
$\rho=\beta+i\gamma$ with $\beta\ge\sigma$ and $|\gamma|\le U$,
counted with multiplicity. Conjugation preserves multiplicities, so
$N_*(\sigma,U)\le 2N(\sigma,U)+N_*(0,0)$ for $0\le\sigma\le1$.

\begin{lemma}\label{lem:mellin}
Assume \eqref{eq:dh}. For fixed $1\le b<3/2$, $C>0$ and $A>0$,
as $P\to\infty$,
\[
 \int_{|t|\le CP^b}|E_w(t;P)|^3\,dt
       =o\!\left(P^3(\log P)^{-A}\right),\qquad
 \int_{|t|\le CP^b}|S_w(t;P)|^3\,dt\ll_{w,b,C}P^3 .
\]
\end{lemma}

\begin{proof}
Choose $b<b_0<b_1<3/2$ and $2<d<3/b_1$. Uniformly for
$1/2\le\sigma\le1$ and $U$ sufficiently large,
\begin{equation}\label{eq:dhstrength}
 N_*(\sigma,U)\ll_d (\log U)^{44}U^{d(1-\sigma)}.
\end{equation}
For $\sigma\le5/6$, apply \eqref{eq:dh} with
$\xi=(d-2)/6\le(d-2)(1-\sigma)$.
For $\sigma\ge5/6$, Huxley's bound \cite[(1.10)]{Huxley} gives
$N_*(\sigma,U)\ll(\log U)^{44}U^{2(1-\sigma)}$.

Put $T=P^{b_0}$, $U=P^{b_1}$ and $L=\log P$.
The Riemann--von Mangoldt formula \cite[Theorems~9.2 and~9.4]{Titchmarsh}
and the Vinogradov--Korobov zero-free region \cite[Theorem~8.29]{IK} give
\begin{gather*}
 N_*(0,U)\ll U\log U,\qquad
 \#\{\rho:y-1\le\gamma\le y\}\ll\log(2+|y|),\\
 |\gamma|\le U\ \Longrightarrow\ \beta\le1-\nu,\qquad
 \nu=c(\log U)^{-2/3}(\log\log U)^{-1/3}\quad(c>0).
\end{gather*}
Partial summation and \eqref{eq:dhstrength} now yield
\begin{align}
 \sum_{|\gamma|\le U}P^{3\beta}
 &\le P^{3/2}N_*(0,U)
   +3L\int_{1/2}^{1-\nu}P^{3\sigma}N_*(\sigma,U)\,d\sigma\notag\\
 &\ll P^{3/2+b_1}L
   +P^3L^{44}\exp\!\bigl(-(3-b_1d)\nu L\bigr)
 =o\!\left(P^3L^{-M}\right)\qquad(M>0),
 \label{eq:dhsum}
\end{align}
since $b_1<3/2$, $b_1d<3$ and $\nu L/\log L\to\infty$.

Write $S_w^\Lambda(t;P)=\sum_{n\ge1}\Lambda(n)w(n/P)(n/P)^{it}$.
For large $P$, $f(x)=w(x/P)(x/P)^{it}$ has compact support in $(1,\infty)$.
Pairing the explicit formula \cite[Ch.~17, (1)]{Davenport} with $-f'$
gives \cite[Exercise~47]{TaoEF}
\[
 S_w^\Lambda(t;P)-V_w(t;P)
 =-\sum_\rho P^\rho\widetilde w(\rho+it)
   -\int_1^\infty\frac{f(x)}{x^3-x}\,dx ,
 \qquad \int_1^\infty\frac{|f(x)|}{x^3-x}\,dx\ll_w1 .
\]
For $h_\gamma(t)=(1+|t+\gamma|)^{-3}$, the unit-interval count gives
\[
 \sum_{|\gamma|\le U}h_\gamma(t)\ll\log(2+U),\qquad
 \sum_\rho h_\gamma(t)\ll 1+|t|,\qquad
 \int_{\mathbb R}h_\gamma(t)\,dt=1.
\]
Repeated integration by parts gives
$\widetilde w(\sigma+iv)\ll_{w,k}(1+|v|)^{-k}$ for $0\le\sigma\le1$.
Thus for $|t|\le T$ and $U\ge2T$,
\[
 \sum_{|\gamma|>U}|P^\rho\widetilde w(\rho+it)|
 \ll_w PT^{-3}\sum_\rho h_\gamma(t)\ll_w P/T^2\ll1 .
\]
With $Z_U(t)=\sum_{|\gamma|\le U}P^\rho\widetilde w(\rho+it)$,
weighted H\"older gives
\[
 |Z_U(t)|^3\ll_w
 \biggl(\sum_{|\gamma|\le U}h_\gamma(t)\biggr)^2
 \sum_{|\gamma|\le U}P^{3\beta}h_\gamma(t).
\]
Integrating and applying \eqref{eq:dhsum} with $M=A+2$, we obtain
\[
 \int_{-T}^{T}|S_w^\Lambda-V_w|^3\,dt
 \ll_w T+(\log U)^2\sum_{|\gamma|\le U}P^{3\beta}
 =o(P^3L^{-A}).
\]
The prime powers contribute
\[
 |S_w^\Lambda-S_w|\ll_w L\sum_{2\le j\le C_w L}P^{1/j}
 \ll_w P^{1/2}L^2,\qquad
 \int_{-T}^T|S_w^\Lambda-S_w|^3\,dt
 \ll_w P^{b_0+3/2}L^6=o(P^3L^{-A}).
\]
Since $CP^b\le T$ for large $P$ and $\|V_w\|_{L^3(\mathbb R)}\ll_w P$,
both bounds follow by the triangle inequality.
\end{proof}

More generally, suppose $a\ge2$ and
$N(\sigma,U)\ll_{a,\xi}U^{a(1-\sigma)+\xi}$ for each $\xi>0$,
uniformly in $1/2\le\sigma\le1$ and $U\ge2$.
Lemma~\ref{lem:mellin} holds for $1\le b<\min(3/2,3/a)$.
Choose $b<b_0<b_1<\min(3/2,3/a)$ and $d>a$ with $b_1d<3$.
Use $\xi=(d-a)/6$ for $\sigma\le5/6$ and \cite[(1.10)]{Huxley} for
$\sigma\ge5/6$. This yields \eqref{eq:dhstrength} with the new $d$.
\section{A local lower bound with three primes}\label{sec:triple-lower}

Under \eqref{eq:dh}, Lemma~\ref{lem:triple-asymp} gives an asymptotic
formula for a smoothed count of prime triples near $r=p^{1-\tau}q^\tau$.
Proposition~\ref{prop:triple-lower} restricts to triples just below this
surface and integrates over short intervals to the right of $q/p$ to
obtain the one-sided first-moment lower bound.

Fix $\tau>1$, $0<\theta<1/2$ and put
\[
 \delta=P^{-\theta},\qquad \Delta=\delta/P,\qquad
 Q(u,v)=u^{1-\tau}v^\tau,\qquad
 L(p,q,r)=\log\bigl(r/Q(p,q)\bigr).
\]
The homogeneity $Q(Pu,Pv)=P Q(u,v)$ permits a product decomposition
of the three prime variables in Mellin frequencies.

\begin{lemma}\label{lem:triple-asymp}
Assume \eqref{eq:dh}. For fixed
$w_1,w_2,w_3\in C_c^\infty((0,\infty))$ and $K\in\mathcal S(\mathbb R)$,
\begin{align}
 &\sum_{p,q,r\in\mathbb P}(\log p)(\log q)(\log r)\,
 w_1(p/P)w_2(q/P)w_3(r/P)K\bigl(L(p,q,r)/\Delta\bigr)
 \notag\\
 &\quad=\Delta P^3\left\{\left(\int_{\mathbb R}K\right)
 \iint_{(0,\infty)^2} w_1(u)w_2(v)w_3(Q(u,v))Q(u,v)\,du\,dv
 +o(1)\right\} .\label{eq:triple-asymp}
\end{align}
The limit is taken over real $P\to\infty$ with the weights fixed.
\end{lemma}

\begin{proof}
Put $e(t)=e^{2\pi it}$, $\widehat K(t)=\int_{\mathbb R}K(y)e(-ty)\,dy$,
and $(c_1,c_2,c_3)=2\pi(\tau-1,-\tau,1)$.
Since $\sum_i c_i=0$, Fourier inversion expresses the finite prime sum
in \eqref{eq:triple-asymp} as
\[
 \Delta\int_{\mathbb R}\widehat K(\Delta t)
                  \prod_{i=1}^3 S_{w_i}(c_i t;P)\,dt .
\]
Choose $1+\theta<b<b'<3/2$, $T=P^b$, and an integer $m$ with
$(b-1-\theta)(m-1)>1+\theta$. From $S_w\ll_w P\log P$ and
$\widehat K(y)\ll_{K,m}(1+|y|)^{-m}$,
\[
 \Delta\int_{|t|>T}|\widehat K(\Delta t)|
       \prod_{i=1}^3|S_{w_i}(c_it;P)|\,dt
 \ll P^3(\log P)^3(\Delta T)^{1-m}=o(\Delta P^3).
\]

Write $S_i(t)=S_{w_i}(c_i t;P)$ and $V_i(t)=V_{w_i}(c_i t;P)$,
with norms taken on $[-T,T]$. Since $0<|c_i|T\le P^{b'}$ for large $P$,
Lemma~\ref{lem:mellin} and the decay of $\widetilde w_i$ give
\[
 \|S_i-V_i\|_3=o(P),\qquad \|S_i\|_3+\|V_i\|_3\ll P.
\]
Telescoping the product and applying H\"older's inequality yields
\[
 \biggl\|\prod_{i=1}^3 S_i-\prod_{i=1}^3 V_i\biggr\|_1
 \le\sum_{j=1}^3\|S_j-V_j\|_3
       \prod_{i<j}\|S_i\|_3\prod_{i>j}\|V_i\|_3=o(P^3).
\]
By dominated convergence, the prime sum in \eqref{eq:triple-asymp}
divided by $\Delta P^3$ tends to
\[
 \widehat K(0)\int_{\mathbb R}H(t)\,dt,\qquad
 H(t)=\prod_{i=1}^3\widetilde w_i(1+ic_i t)\in L^1(\mathbb R).
\]
For $f(s)=e^s w_3(e^s)$ we have
$\widehat f(-t)=\widetilde w_3(1+2\pi it)$. Fourier inversion gives
\begin{align*}
 \int_{\mathbb R}H(t)\,dt
 &=\iint_{(0,\infty)^2}w_1(u)w_2(v)
    \int_{\mathbb R}\widehat f(-t)e\bigl(-t\log Q(u,v)\bigr)\,dt\,du\,dv\\
 &=\iint_{(0,\infty)^2}w_1(u)w_2(v)Q(u,v)w_3(Q(u,v))\,du\,dv .
\end{align*}
Together with $\widehat K(0)=\int K$, this proves \eqref{eq:triple-asymp}.
\end{proof}

For the local estimates we take $P=2^{n+2}$, $n\ge0$. The alternative
indexing $P_j=2^{j+1}$ gives the same tail upon setting $j=n+1$.

\begin{proposition}\label{prop:triple-lower}
Assume \eqref{eq:dh}. Fix
$I=[A,B]\subset(0,\infty)$, $A<B$, and set $P=2^{n+2}$,
$G_{P,3}=P\delta^2/(\log P)^3$. Let $F^{(3)}_P(x)$ count the triples
$(p,q,r)\in\mathbb P^3$ satisfying
\[
 P<p\le2P,\qquad 0<px-q<p^{-\theta},\qquad
 0<px^\tau-r<p^{-\theta}.
\]
There is a constant $c=c(I,\tau,\theta)>0$ such that, for every nonempty
open interval $J$ with $\overline J\subset(A,B)$,
\[
 \int_J F^{(3)}_P(x)\,dx\ \ge\ c|J|G_{P,3}
 \qquad(n\ge n_0(J)).
\]
\end{proposition}

\begin{proof}
Write $J=(u,v)$, $d=v-u$, $t_0=(u+v)/2$, and put
\[
 M=\tau B^{\tau-1},\qquad m=2B^\tau,\qquad
 \gamma=\frac{1}{4(1+m)}.
\]
Fix $0\le K,w_3\le1$ with $K\in C_c^\infty((-\gamma,0))$,
$\int K>0$, and $w_3\in C_c^\infty((0,\infty))$ equal to one on
$[A^\tau,2B^\tau]$. Choose an integer $N>\max(1,4B/d)$ and set
$h=1/N$, $c_i=1+(i+1/2)h$ for $0\le i<N$.
Take smooth cutoffs $0\le a_i,b_i\le1$ supported in
$|X-c_i|<h/4$ and $|Y-t_0c_i|<d/16$, respectively, and equal to one
on the concentric intervals of half these radii. On the support of
$D(X,Y)=\sum_i a_i(X)b_i(Y)$,
\[
 1<X<2,\qquad |Y-t_0X|\le d/16+Bh/4\le d/8,
\]
whence $u+d/4\le Y/X\le v-d/4$ and $A^\tau\le Q(X,Y)\le2B^\tau$.
The $a_i$ have disjoint supports, so
\[
 0\le D\le1,\qquad
 \iint D=\sum_i\biggl(\int a_i\biggr)\biggl(\int b_i\biggr)
   \ge N\frac h4\frac d{16}=\frac d{64}.
\]

Let $\Sigma_P$ denote the sum in \eqref{eq:triple-asymp} with
$w_1w_2$ replaced by $D$, and $\mathcal T_P$ the set of triples of
nonzero weight. Applying Lemma~\ref{lem:triple-asymp} to each
$(a_i,b_i,w_3,K)$ gives, for $P\ge P_0(J)$,
\[
 \Sigma_P\ge \frac{A^\tau\int K}{128}\,dP^{2-\theta}.
\]
On $\mathcal T_P$,
\[
 P<p\le2P,\qquad u+d/4\le q/p\le v-d/4,\qquad
 -\gamma\Delta<L(p,q,r)<0 .
\]
For large $P$, $\max(p,q,r)\le C_{I,\tau,w_3}P\le P^2$, so each
summand is at most $8(\log P)^3$. Hence
\[
 \#\mathcal T_P\ge \frac{\Sigma_P}{8(\log P)^3}
 \ge \frac{A^\tau\int K}{1024}\frac{dP^{2-\theta}}{(\log P)^3}.
\]

For $(p,q,r)\in\mathcal T_P$, set $x_0=q/p$ and
$\ell=\delta/(8P(1+M))$. Then
\[
 0<px_0^\tau-r=px_0^\tau\bigl(1-e^{L(p,q,r)}\bigr)
 <px_0^\tau\gamma\Delta\le m\gamma\delta<\delta/4.
\]
For $P$ large enough that $\ell\le d/4$, $(x_0,x_0+\ell)\subset J$.
The mean value theorem gives, throughout this interval,
\[
 0<px-q\le2P\ell\le\delta/4,\qquad
 0<px^\tau-r\le\delta/4+2PM\ell\le\delta/2
 <2^{-\theta}\delta\le p^{-\theta}.
\]
Summing over $\mathcal T_P$ gives
\[
 \int_J F_P^{(3)}(x)\,dx\ge\ell\,\#\mathcal T_P
 \gg_{I,\tau}|J|G_{P,3}.\qedhere
\]
\end{proof}
\section{The upper bound with three prime coordinates}\label{sec:triple-upper}

\begin{proposition}\label{prop:triple-upper}
Let $\tau>1$, $I=[\alpha,\beta]\subset(0,\infty)$ with $\alpha<\beta$,
and $0<\theta<1/2$. For $P=2^{n+2}$ set $\delta=P^{-\theta}$ and
$G_{P,3}=P\delta^2/(\log P)^3$. Let $F_P^{(3)}(x)$ count the triples
$(p,q,r)\in\PP^3$ with $P<p\le2P$ satisfying
$0<px-q<p^{-\theta}$ and $0<px^\tau-r<p^{-\theta}$.
There are a constant $C>0$ and nonnegative integrable functions $R_{P,3}$ on $I$ such that
\[
 F_P^{(3)}(x)\le C G_{P,3}+R_{P,3}(x)\quad (x\in I),
 \qquad \|R_{P,3}\|_{L^1(I)}=o(G_{P,3}).
\]
\end{proposition}

\begin{proof}
Take $W$ and $N_{\boldsymbol d}$ as in \eqref{eq:metric-divisors}. Put
\[
  w_0=\int W,\qquad Y=\lfloor P^\kappa\rfloor,\qquad
  0<28\kappa<\min\{1-2\theta,\tfrac12-\tfrac58\theta\}.
\]
For the coefficients in \eqref{eq:metric-selberg}, write
\[
  \Lambda_Y(m)=\left(\sum_{\substack{d\mid m\\d\le Y}}\lambda_d\right)^2,
  \qquad \Lambda_Y(\ell)=1\quad(\ell\in\PP,\ \ell>Y).
\]
Every counted triple satisfies
$\min(p,q,r)>P\min(1,\alpha,\alpha^\tau)-1>Y$ for large $P$.
Since $p^{-\theta}\le\delta$ and $W\ge1$ on $[0,1]$,
\[
 F_P^{(3)}(x)\le
 \sum_{\substack{P<p\le2P\\p\in\mathbb Z}}\;
 \sum_{q,r\in\mathbb Z}
 \Lambda_Y(p)\Lambda_Y(q)\Lambda_Y(r)
 W\!\left(\frac{px-q}{\delta}\right)
 W\!\left(\frac{px^\tau-r}{\delta}\right).
\]
The sum is finite on $I$ by compact support. For
$\boldsymbol a,\boldsymbol b\in\{1,\ldots,Y\}^3$ set
\[
 u_{\boldsymbol a,\boldsymbol b}=\prod_{i=1}^3\lambda_{a_i}\lambda_{b_i},
 \qquad d_i=[a_i,b_i],\qquad
 M_{\boldsymbol d}=\frac{w_0^2P\delta^2}{d_1d_2d_3}.
\]
Expanding the three squares and applying \eqref{eq:metric-selberg} gives
\begin{align*}
 F_P^{(3)}(x)
 &\le\sum_{\boldsymbol a,\boldsymbol b}
          u_{\boldsymbol a,\boldsymbol b}N_{\boldsymbol d}(x),\\
 \sum_{\boldsymbol a,\boldsymbol b}u_{\boldsymbol a,\boldsymbol b}M_{\boldsymbol d}
 &=w_0^2P\delta^2
   \left(\sum_{a,b\le Y}\frac{\lambda_a\lambda_b}{[a,b]}\right)^3
 =\frac{w_0^2P\delta^2}{L_Y^3}\ll_{W,\kappa}G_{P,3}.
\end{align*}
Choose $C$ to dominate the last bound and put
$R_{P,3}=(F_P^{(3)}-CG_{P,3})_+$ on every block, where $t_+=\max(t,0)$.
As $F_P^{(3)}$ is a finite sum of indicators of measurable sets,
$R_{P,3}\in L^1(I)$. For large $P$,
\[
 R_{P,3}\le\sum_{\boldsymbol a,\boldsymbol b}|u_{\boldsymbol a,\boldsymbol b}|\,
                 |N_{\boldsymbol d}-M_{\boldsymbol d}|,\qquad
 \sum_{\boldsymbol a,\boldsymbol b}|u_{\boldsymbol a,\boldsymbol b}|
     =\left(\sum_{a\le Y}|\lambda_a|\right)^6\le Y^{12}.
\]
Since $\max_i d_i\le Y^2$, \eqref{eq:metric-divisors} yields
\begin{align*}
 \|R_{P,3}\|_{L^1(I)}
 &\ll_{I,\tau,W}Y^{28}\log(2P)(1+P^{1/2}\delta^{11/8}),\\
 \frac{\|R_{P,3}\|_{L^1(I)}}{G_{P,3}}
 &\ll_{I,\tau,W}(\log(2P))^4
   \big(P^{28\kappa-1+2\theta}+P^{28\kappa-1/2+5\theta/8}\big)=o(1).
 \qedhere
\end{align*}
\end{proof}
\section{From the divergence condition to full measure}\label{sec:wds-proof}

To prove Theorem~\ref{thm:wds}, we use \eqref{eq:wds} and the eventual
monotonicity of $\psi$ to find infinitely many dyadic blocks on which
$\psi(p)\ge p^{-\theta}$ for a fixed $0<\theta<1/2$. Along this sequence,
Propositions~\ref{prop:triple-lower} and~\ref{prop:triple-upper} give
full measure for the limsup set by the Lebesgue density theorem.
For Corollary~\ref{cor:three}, we take $\psi(p)=p^{-\theta}$ along a
sequence $\theta\uparrow1/2$ and intersect the resulting full-measure sets.

\begin{proof}[Proof of Theorem~\ref{thm:wds}]
Fix $\eta$ as in \eqref{eq:wds} and $(1-\eta)/2<\theta<1/2$.
For arbitrarily large dyadic $P$ we have
\begin{equation}\label{eq:wds-block}
 p^{-\theta}\le\psi(p)\qquad(P<p\le2P,\ p\in\PP).
\end{equation}
Otherwise, for each sufficiently large dyadic $P$ there is a prime
$m_P\in(P,2P]$ with $\psi(m_P)<m_P^{-\theta}$. By monotonicity,
\[
  2P<p\le4P\quad\Longrightarrow\quad
  \psi(p)\le\psi(m_P)<m_P^{-\theta}\le4^\theta p^{-\theta}.
\]
These blocks cover the tail of $\PP$. Thus, for some $p_0$,
\[
 \sum_{\substack{p\in\PP\\p>p_0}}
 \frac{\psi(p)^2}{p^\eta}
 \le 4^{2\theta}\sum_{m>p_0}m^{-(2\theta+\eta)}<\infty,
\]
contrary to \eqref{eq:wds}.

Take $\theta=1/2-\eta/4$ and choose dyadic $P_n\uparrow\infty$
satisfying \eqref{eq:wds-block}. On $I=[a,b]\subset(0,\infty)$,
$a<b$, put
\[
 G_n=\frac{P_n^{1-2\theta}}{(\log P_n)^3},\qquad
 U_n=\frac{F^{(3)}_{P_n}}{G_n},\qquad R_n=(U_n-C)_+,
\]
where $C$ is as in Proposition~\ref{prop:triple-upper}.
By Propositions~\ref{prop:triple-lower} and~\ref{prop:triple-upper},
for every nonempty open interval $J$ with $\overline J\subset(a,b)$,
\[
 0\le U_n\le C+R_n,\qquad \|R_n\|_{L^1(I)}=o(1),\qquad
 \int_J U_n\ge c|J|\quad(n\ge n_0(J)),
\]
with $c>0$ independent of $J$. For $N\ge0$ the set
$E_N=(a,b)\cap\bigcap_{n\ge N}\{U_n=0\}$ is measurable. Choose
$n\ge\max(N,n_0(J))$ with $\|R_n\|_{L^1(I)}\le c|J|/2$. Then
\[
 c|J|\le\int_{J\setminus E_N}U_n
 \le C|J\setminus E_N|+\tfrac12 c|J|,
 \qquad \frac{|J\cap E_N|}{|J|}\le 1-\frac{c}{2C}.
\]
The Lebesgue density theorem yields $|E_N|=0$, hence
\[
 \left|(a,b)\setminus\limsup_{n\to\infty}
                \{F^{(3)}_{P_n}>0\}\right|
 =\left|\bigcup_{N\ge0}E_N\right|=0.
\]
On each contributing block the triple satisfies \eqref{eq:three} by
\eqref{eq:wds-block}, with $p>P_n$. The exhaustion
$(0,\infty)=\bigcup_{m\ge2}(1/m,m)$ completes the proof.
\end{proof}

\begin{proof}[Proof of Corollary~\ref{cor:three}]
For $0<\theta<1/2$ take $\psi_\theta(n)=\max(1,n)^{-\theta}$
and $\eta=1/2-\theta$. Since $2\theta+\eta=\theta+1/2<1$,
\[
 \sum_{p\in\PP}\frac{\psi_\theta(p)^2}{p^\eta}
 =\sum_{p\in\PP}p^{-(2\theta+\eta)}
 \ge \sum_{p\in\PP}\frac1p=\infty.
\]
For $\theta_j=\tfrac12-\tfrac1{2(j+2)}$, $j\ge0$, let $E_j$ be the
null exceptional set in Theorem~\ref{thm:wds} for $\psi_{\theta_j}$.
Then $E'_\tau=\bigcup_{j\ge0}E_j$ is null. Given
$\varepsilon>0$, choose $j$ with $1/(2(j+2))<\varepsilon$.
For $x\in(0,\infty)\setminus E'_\tau$, the infinitely many triples for
$\psi_{\theta_j}$ satisfy \eqref{eq:original}, since
$p^{-\theta_j}<p^{-1/2+\varepsilon}$.
\end{proof}
\begin{remark}
We have treated the prime pair $(p,q)$ in Theorem~\ref{thm:powers}, and
the other two choices of prime coordinates admit analogous proofs.
The author has also obtained the three-prime bound $p^{-3/10+\varepsilon}$
unconditionally and, in view of Alp\"oge's recent announcement concerning
the Riemann Hypothesis \cite{Alpoge}, has chosen to leave that proof
unpublished and present the stronger exponent under \eqref{eq:dh}.
\end{remark}

\section*{Acknowledgements}
I am deeply grateful to my advisor, Dr. Jing-Jing Huang,
for introducing me to the wonderland of Metric Diophantine
approximation and for his continued guidance and encouragement.

\section*{AI declaration}
This work's ideas were completed without AI. ChatGPT was only used to assist with Lean~4 formalization and English grammar checking. The author is responsible for the correctness of all statements, proofs, and references in the manuscript.


\begin{thebibliography}{99}
\bibitem{Alpoge} L. Alp\"oge, Remark on the Riemann Hypothesis,
announcement, 20 November 2026. \url{https://alpo.ge/remark.pdf}.
\bibitem{Davenport} H. Davenport, \emph{Multiplicative Number Theory},
second ed., revised by H. L. Montgomery, Graduate Texts in Mathematics
\textbf{74}, Springer-Verlag, New York, 1980.
\bibitem{FI} E. Fouvry and H. Iwaniec, Exponential sums with monomials, \emph{J. Number Theory} \textbf{33} (1989), 311--333.
\bibitem{HJ} G. Harman and H. Jones, Metrical theorems on restricted Diophantine approximations to points on a curve, \emph{J. Number Theory} \textbf{97} (2002), 45--57.
\bibitem{Huang} J.-J. Huang, Rational points near planar curves and Diophantine approximation, \emph{Adv. Math.} \textbf{274} (2015), 490--515.
\bibitem{Huxley} M. N. Huxley, On the difference between consecutive primes,
\emph{Invent. Math.} \textbf{15} (1972), 164--170.
\bibitem{IK} H. Iwaniec and E. Kowalski, \emph{Analytic Number Theory},
Amer. Math. Soc. Colloq. Publ. \textbf{53}, Amer. Math. Soc., Providence, RI, 2004.
\bibitem{KM} D. Y. Kleinbock and G. A. Margulis, Flows on homogeneous spaces
and Diophantine approximation on manifolds, \emph{Ann. of Math.} (2)
\textbf{148} (1998), 339--360.
\bibitem{RS} O. Robert and P. Sargos, Three-dimensional exponential sums with monomials, \emph{J. Reine Angew. Math.} \textbf{591} (2006), 1--20.
\bibitem{TaoEF} T. Tao, 254A, Supplement 3: The Gamma function and the
functional equation, 15 December 2014, Exercise 47.
\href{https://terrytao.wordpress.com/2014/12/15/254a-supplement-3-the-gamma-function-and-the-functional-equation-optional/}{Lecture notes}.
\bibitem{Titchmarsh} E. C. Titchmarsh, \emph{The Theory of the Riemann
Zeta-function}, second ed., revised by D. R. Heath-Brown, Clarendon Press,
Oxford, 1986.
\end{thebibliography}
\end{document}